\pdfoutput=1
\documentclass[twocolumn]{jsiamletters}
\usepackage{tikz}
\usetikzlibrary{patterns}
\affiliation{Otemon Gakuin University}{2-1-15 Nishiai, Ibaraki, Osaka 567-8502, Japan}
\authorinfo{Tomonori Kouya}{1*}{t-koya@haruka.otemon.ac.jp}
\email{t-koya@haruka.otemon.ac.jp}
\title{Accelerating multiple-precision complex LU decomposition
       with the 2M method on Ozaki scheme II}
\abstract{For multiple-precision complex LU decomposition beyond binary64,
we run all large matrix products, including those in the panel factorization and
the triangular solves, on Ozaki scheme II with the 2M method, which needs two
real modular products per modulus instead of three. With pivots predicted
in binary64 under a threshold test, the LU of order 2048 in our library
mpoz2 becomes 1.9--2.9 times faster than the Schur-update-only version on an
H100 and 2.1--2.4 times on a GB10 GPU, with the accuracy and backward error of plain MPC on both GPUs. At 12544 bits, slicing with modular Toom--Cook cuts the time
on a GB10 from 811\,s to 305\,s.}
\keywords{multiple-precision arithmetic, Ozaki scheme II, complex matrix multiplication, 2M method, LU decomposition}

\newcommand{\Ar}{A_{\mathrm r}}
\newcommand{\Ai}{A_{\mathrm i}}
\newcommand{\Br}{B_{\mathrm r}}
\newcommand{\Bi}{B_{\mathrm i}}
\newcommand{\Cr}{C_{\mathrm r}}
\newcommand{\Ci}{C_{\mathrm i}}

\begin{document}

\maketitle

%----------------------------------------------------------------------
\section{Introduction}

Ozaki scheme II~\cite{ozaki2} computes the product of scaled integer matrices exactly by reducing it to products of residue matrices modulo small pairwise coprime
moduli $m_1,\dots,m_L$, evaluated on low-precision matrix engines, followed
by the Chinese remainder theorem (CRT). It moves the $O(n^3)$ work of a
multiple-precision product onto vendor-optimized DGEMM or INT8 kernels; we
showed that this pays off on CPUs with integer matrix extensions~\cite{kouya_cpu}
and used it for the Schur update of a blocked multiple-precision LU
decomposition~\cite{kouya_lu}.
For complex matrices, Uchino et al.~\cite{uchino2025z} gave a CRT-based
emulation, and Caday~\cite{caday2m} observed that modulo $m$ whose prime
factors are all $\equiv 1 \pmod 4$ the polynomial $x^2+1$ splits, so that a
complex product costs only two real products (the 2M method).
Zhang~\cite{binlu} solves linear systems to binary64 accuracy on GPU
neural accelerators with Ozaki-II trailing updates (2M for complex
matrices), binary32/64 panels and iterative refinement.

Most Ozaki-scheme work targets binary64 and competes with hardware FP64,
which pays off only for a large INT8-to-FP64 ratio~\cite{abdelfattah}. Our
reference is MPFR/MPC: at binary64 accuracy our LU is 29--37 times slower
than \texttt{zgetrf}, and as Lange and Rump~\cite{langerump} also find,
splitting pays off mainly at multiple precision.

In a blocked LU, however, a faster product only shortens the Schur update;
the panel factorization and the triangular solve stay in scalar
multiple-precision arithmetic and soon dominate. This letter reports how far
the whole \emph{multiple-precision complex} LU with partial pivoting can be
accelerated when (i) complex products use the 2M method, (ii) the panel and
the triangular solve are also rewritten as products, and (iii) at very high
precision the conversion and CRT costs, which grow as $t^2$ in the working
precision $t$, are cut by slicing.
Unlike~\cite{binlu}, the panel is also made of Ozaki-II products, with
pivot rows predicted in binary64 and accepted under a threshold test that
bounds every multiplier by $1+2^{-20}$, and the factorization is computed
directly at the target precision, every product being exact on the scaled integers (accurate, not exact, on the sliced path of Sect.~3) and rounded once; the tested ill-conditioned matrices are thus handled without iterative refinement.
Choosing a panel's pivot rows first resembles the tournament pivoting of CALU~\cite{calu}; inverted diagonal blocks are used in parallel TRSM~\cite{wicky}, and explicit inverses are analysed in~\cite{ducroz}.
Everything is implemented in mpoz2~\cite{mpoz2}, which also ships
complex GEMM and LU in eight expansion types from binary32 to QD as a
baseline.

%----------------------------------------------------------------------
\section{Ozaki scheme II and the 2M method}

Each row of $A$ and each column of $B$ is scaled by a shared power of two
and rounded to $t$-bit integers, $t=p+16+\lceil\log_2K\rceil$ for the target
precision $p$ (16 guard bits). Their residues modulo $m_l$ are multiplied
exactly by the engine (DGEMM requires $K(m_l/2)^2 \le 2^{53}$), and CRT
recovers the exact integer product provided that
$\log_2 \prod_l m_l \ge 2t + \log_2 K + 2$; the result is rounded once.
The product is thus exact for the scaled operands, not for $A$ and $B$
themselves: an entry far below the largest one of its row or column keeps
fewer than $t$ bits~\cite{abdelfattah}, so the input quantization error in the product is bounded normwise, by about $2^{-t}K\max|a|\max|b|$ per row and column; the final rounding to $p$ bits comes on top.
The cost is $O(n^2Lt)$ for the conversion, reduction and CRT and $O(n^3L)$
for the products, with $L\propto t$.

If every prime factor of $m$ is $\equiv 1 \pmod 4$, there is $j$ with
$j^2\equiv-1 \pmod m$. With $\hat A=\Ar+j\Ai$, $\check A=\Ar-j\Ai$ and
likewise for $B$,
\begin{align}
\hat C &= \hat A\hat B, \qquad \check C=\check A\check B, \notag\\
\Cr &= \frac{\hat C+\check C}{2}, \qquad
\Ci = \frac{\hat C-\check C}{2j} \pmod m, \label{eq:2m}
\end{align}
i.e., two real products per modulus against three for Karatsuba (3M) and
four for the schoolbook method (4M). All operations in \eqref{eq:2m} are
exact modulo $m$, so for the same scaled operands and enough CRT capacity
2M and 3M reconstruct the same integer product and give bit-identical
results~\cite{caday2m}, free of the instability of floating-point
3M~\cite{higham1992}.
For $C=AA^{H}$ one has $\check C=\hat C^{\mathsf T}$, so a Hermitian rank-$k$
update needs only one real product per modulus~\cite{caday2m}. With the
binary64 engine, prime moduli $\equiv 1 \pmod 4$ of about 21.5 bits are plentiful
and a pure 2M plan was found at every precision we used (up to 12544 bits). Since the real and imaginary parts are mixed before the product, they share one exponent per row; this may reduce the relative accuracy of a small imaginary part, while retaining the absolute normwise error bound for the full complex product.

On the GB10 CPU and the Xeon CPU (binary64 engine, $n\ge 1024$,
$p=53$--212) the ratio of the product stage of 3M to that of 2M is
1.42--1.54, close to $3/2$, and the whole complex GEMM becomes 1.09--1.44 times faster. Since 2M shortens only
the product stage, the overall speedup is $S=1+(r-1)f$, where $r$ is the
stage ratio and $f$ the share of the stage in the 2M time; on six engines
it agrees with the measurement within 0.05 (Table~\ref{tab:amdahl}). As $r$ is structural and $f$ machine-dependent, the faster the matrix engine, the smaller the gain.

\begin{table}[t]
\centering\small
\caption{Complex GEMM, $n=4096$, $p=212$: share $f$ of the product stage in
the 2M time, stage ratio $r$ (3M/2M), and speedup of 2M over 3M, predicted
by $1+(r-1)f$ and measured. GPUs use INT8 tensor cores.}
\label{tab:amdahl}
\begin{tabular}{lcccc}
\hline
engine & $f$ & $r$ & pred. & meas. \\
\hline
GB10 CPU, DGEMM   & 0.84 & 1.50 & 1.42 & 1.40 \\
Xeon 6526Y, DGEMM & 0.67 & 1.53 & 1.36 & 1.31 \\
GB10 CPU, i8mm    & 0.47 & 1.31 & 1.15 & 1.10 \\
Xeon 6526Y, AMX   & 0.17 & 1.32 & 1.05 & 1.01 \\
GB10 GPU          & 0.36 & 1.23 & 1.08 & 1.08 \\
H100 GPU          & 0.16 & 1.23 & 1.04 & 1.00 \\
\hline
\end{tabular}
\end{table}

\begin{table}[t]
\centering\small
\caption{Whole LU time [s], complex random matrices of order 2048, best
over $b$ and $B$  (MPC: $b=64$). ``Schur'': only the Schur update on
Ozaki~II (2M). ``LU2'': all products on Ozaki~II with 2M (OzII) or on
Ozaki~I with 3M (OzI).}
\label{tab:lu}
\begin{tabular}{ll|rrrr}
\hline
 & & \multicolumn{4}{c}{$p$} \\
 & & 106 & 212 & 424 & 848 \\
\hline
Xeon & MPC      & 31.69 & 36.13 & 41.10 & 69.07 \\
CPU  & Schur    & 3.51 & 4.38 & 6.12 & 13.45 \\
     & LU2-OzII & \textbf{2.09} & \textbf{2.50} & \textbf{3.59} & \textbf{6.57} \\
     & LU2-OzI  & 2.16 & 3.10 & 5.74 & 15.07 \\
\hline
H100 & Schur    & 3.26 & 3.07 & 3.86 & 6.84 \\
GPU  & LU2-OzII & \textbf{1.11} & \textbf{1.34} & \textbf{2.02} & \textbf{2.89} \\
     & LU2-OzI  & 1.23 & 1.58 & 2.32 & 4.33 \\
\hline
GB10 & MPC      & 35.85 & 41.88 & 56.38 & 115.13 \\
CPU  & Schur    & 7.14 & 9.40 & 16.19 & 31.99 \\
     & LU2-OzII & \textbf{3.88} & \textbf{5.30} & \textbf{9.13} & \textbf{18.96} \\
     & LU2-OzI  & 4.18 & 7.22 & 17.21 & 49.93 \\
\hline
GB10 & Schur    & 5.84 & 7.36 & 9.99 & 17.59 \\
GPU  & LU2-OzII & \textbf{2.47} & \textbf{3.14} & \textbf{4.66} & \textbf{8.52} \\
     & LU2-OzI  & 4.03 & 6.82 & 16.57 & 50.29 \\
\hline
\end{tabular}
\end{table}

\begin{table*}[t]
\centering\small
\caption{Whole LU time [s] versus $n$, complex random matrices, $b=64$ (so that small $n$ has several panels), $B=512$; ``Schur'' on the CPU, LU2 (Ozaki~II, 2M) on the CPU or the GPU; fastest in bold.}
\label{tab:nsweep}
\begin{tabular}{r|rrrr|rrrr|rrrr}
\hline
 & \multicolumn{4}{c|}{GB10, $p=212$} & \multicolumn{4}{c|}{GB10, $p=848$}
 & \multicolumn{4}{c}{Xeon / H100, $p=212$} \\
$n$ & MPC & Schur & LU2 & LU2-GPU & MPC & Schur & LU2 & LU2-GPU
 & MPC & Schur & LU2 & LU2-GPU \\
\hline
128  & 0.037 & \textbf{0.026} & 0.057 & 0.060 & \textbf{0.064} & 0.071 & 0.139 & 0.100 & 0.036 & \textbf{0.027} & 0.052 & 0.030 \\
256  & 0.123 & \textbf{0.077} & 0.151 & 0.148 & 0.398 & 0.327 & 0.363 & \textbf{0.286} & 0.132 & 0.062 & 0.101 & \textbf{0.055} \\
512  & 0.867 & \textbf{0.373} & 0.473 & 0.398 & 2.44 & 1.34 & 1.21 & \textbf{0.935} & 0.738 & 0.243 & 0.292 & \textbf{0.143} \\
1024 & 5.90 & 2.09 & 1.81 & \textbf{1.24} & 16.00 & 6.68 & 5.35 & \textbf{3.44} & 5.33 & 1.14 & 0.840 & \textbf{0.433} \\
2048 & 41.88 & 9.52 & 6.43 & \textbf{3.96} & 115.13 & 33.63 & 22.07 & \textbf{13.85} & 36.13 & 4.29 & 2.89 & \textbf{1.47} \\
4096 & 326.84 & 50.54 & 27.27 & \textbf{16.44} & 890.50 & 192.07 & 100.20 & \textbf{67.66} & 273.75 & 23.08 & 12.95 & \textbf{6.17} \\
\hline
\end{tabular}
\end{table*}

\begin{table*}[t]
\centering\small
\caption{Whole LU time [s], complex Lotkin matrices: LU2 with 2M, and ``new''
(real embedding, slicing, Toom-$n_s$, $n_s=8$--12 by a cost model; default for $t\ge 2500$, tuned on the GB10).}
\label{tab:lotkin}
\begin{tabular}{rr|rr|rr|rr|rr}
\hline
 & & \multicolumn{2}{c|}{Xeon CPU} & \multicolumn{2}{c|}{H100 GPU}
 & \multicolumn{2}{c|}{GB10 GPU} & \multicolumn{2}{c}{GB10 CPU} \\
$n$ & $p$ & Schur & 2M & 2M & new & 2M & new & 2M & new \\
\hline
1024 & 6272  & 41.84 & 32.00 & \textbf{13.09} & 14.17 & 52.9  & \textbf{34.4}  & 109.9  & \textbf{58.9} \\
2048 & 12544 & 580.6 & 439.8 & \textbf{68.17} & 78.72 & 811.4 & \textbf{304.5} & 1407.5 & \textbf{529.9} \\
\hline
\end{tabular}
\end{table*}

%----------------------------------------------------------------------
\section{LU decomposition with all products on Ozaki scheme II}

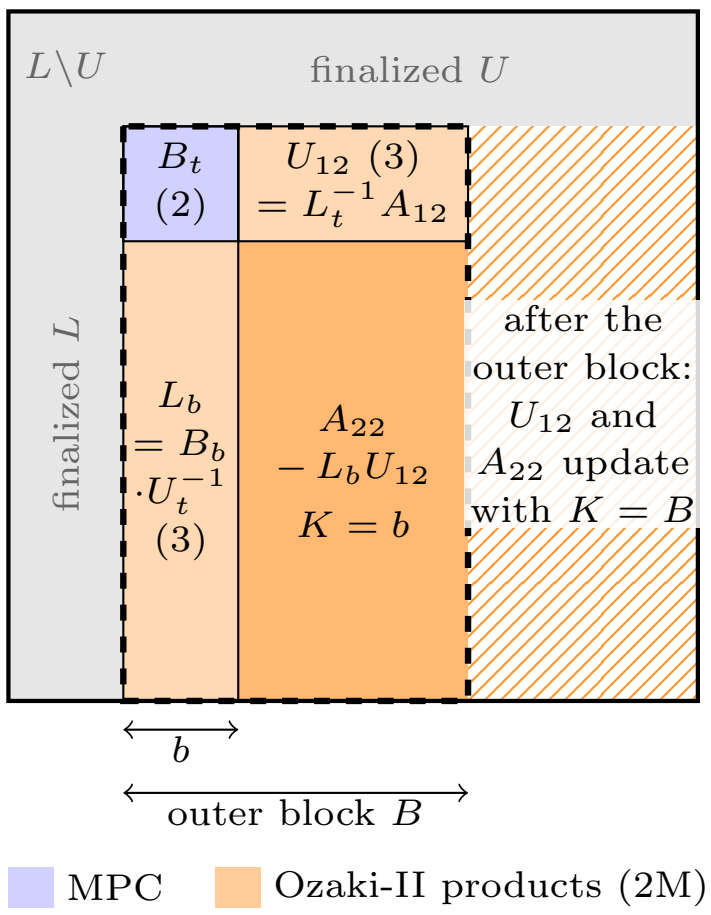
\begin{figure}[t]
\centering
% One step of LU2 (letter.tex); needs tikz (dvipdfmx driver) and the patterns library
\begin{tikzpicture}[x=3.8mm,y=-3.8mm,every node/.style={font=\scriptsize,inner sep=1pt}]
\fill[black!10] (0,0) rectangle (2,12);
\fill[black!10] (0,0) rectangle (12,2);
\node[black!60] at (1,1) {$L\backslash U$};
\node[black!60] at (7,1) {finalized $U$};
\node[black!60,rotate=90] at (1,7) {finalized $L$};
\fill[blue!18] (2,2) rectangle (4,4);
\fill[orange!30] (2,4) rectangle (4,12);
\fill[orange!30] (4,2) rectangle (8,4);
\fill[orange!55] (4,4) rectangle (8,12);
\fill[pattern=north east lines,pattern color=orange!80] (8,2) rectangle (12,12);
\draw (2,2) rectangle (4,12);
\draw (2,2) rectangle (4,4);
\draw (4,2) rectangle (8,4);
\draw[thick] (0,0) rectangle (12,12);
\draw[very thick,dashed] (2,2) rectangle (8,12);
\node[align=center] at (3,3) {$B_t$\\(2)};
\node[align=center] at (3,8) {$L_b$\\$=B_b$\\$\cdot U_t^{-1}$\\(3)};
\node[align=center] at (6,3) {$U_{12}$ (3)\\$=L_t^{-1}A_{12}$};
\node[align=center] at (6,8) {$A_{22}$\\$-\,L_bU_{12}$\\[2pt]$K=b$};
\node[align=center,fill=white,fill opacity=0.85,text opacity=1] at (10,7)
  {after the\\outer block:\\$U_{12}$ and\\$A_{22}$ update\\with $K=B$};
\draw[<->] (2,12.5) -- (4,12.5) node[midway,below] {$b$};
\draw[<->] (2,13.6) -- (8,13.6) node[midway,below] {outer block $B$};
\fill[blue!18] (0,14.9) rectangle (0.8,15.6); \node[right] at (0.9,15.25) {MPC};
\fill[orange!40] (3.6,14.9) rectangle (4.4,15.6); \node[right] at (4.5,15.25) {Ozaki-II products (2M)};
\end{tikzpicture}
\caption{One step of LU2. After the pivot rows of the panel are predicted
in binary64 (step 1), only the $b\times b$ block $B_t$ is factored in MPC;
$L_b$, $U_{12}$ and the update are Ozaki-II products (the Schur-update-only LU does the whole panel and $U_{12}$ in MPC).}
\label{fig:lu2}
\end{figure}

When only the Schur update $A_{22}\leftarrow A_{22}-L_{21}U_{12}$ is
replaced, the update is a thin product with $K=b$ whose conversion and CRT
cost $O(n^2Lt)$ per panel regardless of $K$, and the panel stays in MPC. On
the GB10 CPU ($n=2048$, $p=212$) the panel then takes 60\% of the time, the
whole LU is only 4.4 times faster than plain MPC, and 2M gains only 1.09
over 3M.
We therefore restructure each panel of width $b$ as follows
(Fig.~\ref{fig:lu2}).
\begin{enumerate}
\item Predict the pivot rows by GEPP in binary64 on column-scaled data,
  comparing $|z|^2$; if the cancellation depth $d$ (largest drop, in bits, of a pivot below the largest original entry of its column) exceeds $53-20$ bits, repeat it in MPC from 128 bits, at least doubling until $d+128$ fits (at most $p$, else fall back).
\item Factor the selected $b\times b$ block $B_t=L_tU_t$ without pivoting at
  the target precision and form $L_t^{-1}$ and $U_t^{-1}$ recursively with
  Ozaki-II products.
\item Compute $L_b=B_bU_t^{-1}$ and $U_{12}=L_t^{-1}A_{12}$ by Ozaki-II products.
\item Accept if all computed multipliers, in the strict lower part of $L_t$ and in $L_b$, satisfy $|\hat l_{ij}|\le\tau=1+2^{-20}$; otherwise fall back to the classical panel. In exact arithmetic every pivot is then within a factor $\tau$ of the largest candidate of its column (threshold partial pivoting): the rows may differ from GEPP for nearly equal candidates, but the growth factor obeys the bound $(1+\tau)^{n-1}$.
\item Use panels of width $b=128$ inside outer blocks of width $B=256$--$512$, so that the trailing update outside them has inner dimension $B$.
\end{enumerate}
Every product goes through the same engine, Ozaki II with 2M or, for comparison, Ozaki I (binary64 slices) with 3M; on a GPU all
of them, including the residues and CRT, run on the device; only the
factorization of $B_t$ and the pivot prediction stay in MPC. Products with
the graded inverse $L_t^{-1}$ widen $t$ by the largest exponent spread
within its rows plus 16 bits, so that its small entries keep the target precision: by 24--33 bits (10--14\%) at $p=212$ for our test matrices except Wilkinson (46), and by up to 113 bits (4\%) for Lotkin at $p=3136$.

At very high precision the 2M driver needs about $10^3$ moduli for
$p=12544$, and the $O(t^2)$ conversion and CRT dominate. For $t\ge 2500$
bits we therefore switch to the real embedding
\begin{align}
\begin{bmatrix}\Ar & -\Ai\\ \Ai & \Ar\end{bmatrix}
\begin{bmatrix}\Br\\ \Bi\end{bmatrix}
=\begin{bmatrix}\Cr\\ \Ci\end{bmatrix},
\end{align}
which costs twice the product work of 2M but reuses the slicing of the real
driver: the integers are cut into $n_s$ chunks needing about $L/n_s$ moduli
each, and the chunk products, a polynomial product over
$\mathbb{Z}/m\mathbb{Z}$, are computed by Toom-$n_s$ with $2n_s-1$
evaluation points $0,1,\dots,2n_s-2$. Every modulus is a prime larger than
$2n_s-2$, so the differences of the points are invertible and the
interpolation is exact modulo $m$; the evaluations are re-centred into
$(-m/2,m/2]$, so that the exactness bound is unchanged, and each
coefficient of the product polynomial is recovered by CRT over moduli whose
product exceeds $2^{2w+3}Kn_s$ ($w\approx t/n_s$ is the chunk width).
With $K$ the inner dimension of the embedded real product, the coefficients $S_g$ of weight $2^{wg}$, $|S_g|\le Kn_s2^{2w}$, are dropped for $g<g_0$, $g_0$ being the largest integer with $n_s2^{w(g_0+1)}\le 2^{t-9}$; their total is below $Kn_s2^{2w}\sum_{g<g_0}2^{wg}<K2^{t-8}$, i.e., $2^{-t-8}$ times the bound $K2^{2t}$ of the result and below the scale of the input quantization error bound, so this path is accurate rather than exact. The number of products stays near $2L$ while the conversion
and CRT shrink by about $1/n_s$. The Toom step also runs on the GPU.
Unlike the FP8 Karatsuba of~\cite{uchino_fp8}, whose sums must stay exact
integers, the evaluations here are reduced modulo $m$. The idea came from a
personal communication with K.~Ozaki; the method is that of the Toom--Cook
kernels of GMP~\cite{gmp}.

\begin{table}[t]
\centering\small
\caption{Accuracy on the GB10 CPU ($p=212$ unless noted): correct bits and
$\log_2\frac{\|PA-LU\|_\infty}{\|A\|_\infty}$, plain MPC / LU2 ($b=64$).}
\label{tab:acc}
\begin{tabular}{lr|c|c}
\hline
matrix & $n$ & correct bits & $\log_2$ backward err. \\
\hline
random & 1024 & 198.5/200.5 & $-206.0$/$-207.6$ \\
nearly real & 1024 & 199.5/197.5 & $-206.4$/$-208.1$ \\
$e^{\phi\,\mathrm{randn}}$ & 1024 & 199.5/199.5 & $-206.0$/$-207.5$ \\
randsvd $10^{32}$ & 1024 & 107.5/107.5 & $-210.3$/$-210.6$ \\
paired rows & 1024 & 119.5/118.5 & $-206.4$/$-207.4$ \\
Wilkinson & 128 & 87.5/87.5 & $-93.7$/$-93.7$ \\
Lotkin, $p=3136$ & 512 & 546.5/546.5 & $-3138.9$/$-3138.9$ \\
\hline
\end{tabular}
\end{table}

\begin{table}[t]
\centering\small
\caption{Complex LU, $n=2048$, GB10, time [s]: binary32/64, vendor \texttt{cgetrf}/\texttt{zgetrf} / our blocked LU ($b=64$); DS--QD, expansion arithmetic. LU2 (2M):
3.43, 3.84, 4.38, 5.27\,s (CPU), 2.17, 2.50, 2.75, 3.13\,s (GPU) for
$p=53$, 106, 159, 212.}
\label{tab:dtq}
\begin{tabular}{lr|rr}
\hline
type & bits & CPU & GPU \\
\hline
binary32 & 24 & 0.052 / 0.365 & 0.008 / 0.129 \\
DS & 48 & 1.40 & 0.30 \\
binary64 & 53 & 0.092 / 0.567 & 0.074 / 0.466 \\
TS & 72 & 19.2 & 0.73 \\
QS & 96 & 45.6 & 1.17 \\
DD & 106 & 1.97 & 3.85 \\
TD & 159 & 14.4 & 17.1 \\
QD & 212 & 28.4 & 38.6 \\
\hline
\end{tabular}
\end{table}

%----------------------------------------------------------------------
\section{Numerical experiments}

We used two machines: two Intel Xeon Gold 6526Y (32 cores in all) with an
NVIDIA H100 NVL, and an NVIDIA GB10 (20 Arm cores and a Blackwell GPU with
FP64:FP32 $\approx$ 1:30). All LU runs use the binary64 engine. The
matrices are complex random ones, with entries uniform in
$[-1,1]+[-1,1]\mathrm{i}$, complex Lotkin matrices (first row ones,
$a_{kl}=1/(k+l-1+0.5\mathrm{i})$ otherwise) and the test matrices of the accuracy study below. We solve $Ax=b$ for $x=(1+\mathrm{i})(1,\dots,1)^{\mathsf T}$,
$b=Ax$ rounded to $p$ bits, and count the correct bits
$\min_k\bigl(-\log_2\frac{|\hat x_k-x_k|}{|x_k|}\bigr)$.

Table~\ref{tab:lu} shows that LU2 with Ozaki II is the fastest variant on
every machine. On the GPUs it is 1.9--2.9 (H100) and 2.1--2.4 (GB10) times
faster than the Schur-update-only LU, which gains little from the H100 over
the Xeon (1.1--2.0 times), whereas LU2 gains a further 1.8--2.3 times: a
fast product reaches the whole LU only when the panel is also made of
products. On the CPUs LU2 is 1.7--2.0 times faster than the
Schur-update-only LU and 6.1--15 times faster than plain MPC. Ozaki I gives the same accuracy, but its slice products grow
quadratically with the number of slices and cannot use 2M, so it falls behind as $p$ grows.
Separating the effects on the GB10 CPU ($p=212$; Schur-update-only LU
10.29/9.40\,s with 3M/2M, LU2 5.86/5.34\,s, without outer blocks 6.40/5.62\,s), the panel on products gains 1.76, 2M 1.10 and two-level blocking 1.05--1.09.

Table~\ref{tab:nsweep} shows the dependence on $n$. Among the tabulated sizes, the Schur-update-only LU beats MPC from $n=128$--256, LU2 from $n=256$--512 on the CPUs and 128--512 on the GPUs; at $p=212$ and $n\le 512$ the Schur-update-only LU is still faster than LU2 on the CPUs, since the panel products are thin.
At $n=4096$, $p=212$, LU2 is 12 (GB10) and 21 (Xeon) times faster than MPC on the CPU, 20 and 44 times with the GPU.

Table~\ref{tab:lotkin} shows the high-precision end. With 2M, the H100
makes the LU of order 2048 6.5 times faster than LU2 on the Xeon; the MPC
part of the panel on the CPU now takes 63\% of the time. On the GB10, whose
FP64 is weak, the real embedding with slicing and Toom-$n_s$ cuts the
product part from 686\,s to 232\,s on the GPU and the whole LU by 2.7 times
on both the GPU and the CPU; below the 2500-bit threshold 2M stays faster.
The H100, with 30\,TFLOPS of FP64 (60 on its tensor cores)~\cite{h100}, is
the opposite case: the new path is 8\% and 15\% slower on its GPU, though on its Xeon CPU it is 1.3--2.1 times faster. As recent GPUs, like the GB10, trade FP64 for low-precision throughput~\cite{abdelfattah,gb300}, the threshold must follow the machine's FP64 rate.

Turning to accuracy (Table~\ref{tab:acc}), except for the Wilkinson matrix with its large pivot growth, the backward error (residual accumulated at $p+64$ bits) is within about two orders of magnitude of $u_p$, and never worse for LU2 than for MPC. The correct bits are consistent with $p-\log_2\kappa$ (randsvd up to $\kappa=10^{128}$ at $p=848$) and agree with MPC within 2.5 bits in every run. On both GPUs each run matches its CPU run to all printed digits, and the H100 machine gives the backward errors of Table~\ref{tab:acc} (its nearly real and $e^{\phi\,\mathrm{randn}}$ matrices differ, being generated per thread), and for the Lotkin matrices of Table~\ref{tab:lotkin} the sliced path gives 2142.0/1081.0 bits ($n=2048$/1024) against 2142.5/1078.5 for 2M on every device. In the paired-rows matrix each odd row equals the previous one up to a relative $2^{-80}$, invisible in binary64; LU2 then picks a row other than GEPP in 1018 of 1024 steps, yet all multipliers stay below $\tau$ and the backward error is unchanged. Rows spanning 2039 binary orders (real Vandermonde, $n=256$,
$p=1696$) give 1285 correct bits (MPC: 1286). None of our 809 LU2 runs fell back; only Lotkin, Hilbert, Vandermonde and randsvd $10^{128}$ needed MPC re-prediction.

With the same panel restructuring (only the diagonal block in MPC), the Cholesky
decomposition on the GB10 CPU becomes 2.5--3.1 times faster than the
Schur-update-only version and 7--14 times faster than MPC with the same
accuracy ($n\le 2048$, $p\le 212$, $\kappa=10^8$).

Against expansion arithmetic (Table~\ref{tab:dtq}), LU2 wins from DD upward on the GPU (12 times for QD) and from TD upward on the CPU (5.4 times); up to binary64 the vendor LU wins.

%----------------------------------------------------------------------
\section{Concluding remarks}

2M cuts the product work of complex GEMM by a third with bit-identical
results, but in LU this gain and the larger one of GPUs reach the whole
decomposition only once the panel and the triangular solves are Ozaki-II
products; threshold pivoting with predicted rows kept the backward error at
the level of MPC in all tests. Future work: the MPC block on products, an error analysis of the whole LU, a cost model for the slicing threshold, and a comparison with binary64 LU plus accurate residuals~\cite{langerump}.

\acknowledgments
This work was supported by JSPS KAKENHI Grant Number JP26K14846.

\references

\end{document}